\documentclass[reqno,12pt]{amsart}
\usepackage{amssymb}
\usepackage{enumitem}
\usepackage[margin=1.25in]{geometry}
\usepackage{hyperref}
\usepackage{xcolor}
\allowdisplaybreaks[1]
\numberwithin{equation}{section}
\newtheorem{theorem}{Theorem}[section]
\newtheorem{lemma}[theorem]{Lemma}
\newtheorem{proposition}[theorem]{Proposition}

\newcommand{\R}{\mathbb R}
\newcommand{\N}{\mathbb N}
\newcommand{\Vect}{\mathrm{Vect}(\mathbb R)}
\newcommand{\K}{\mathcal K(1)}
\newcommand{\slt}{\mathfrak{sl}(2)}
\newcommand{\osp}{\mathfrak{osp}(1|2)}
\newcommand{\Fl}{\mathcal F}
\newcommand{\sFl}{\mathfrak F}
\newcommand{\Db}{\bar D}
\newcommand{\eb}{\mathbf e}

\begin{document}

\title[Invariant operators via one extra generator]{$\Vect$- and $\K$-invariant differential operators on weighted densities via one extra generator}

\author[Ben Ammar]{Mabrouk Ben Ammar}
\address{Universit\'e de Sfax, Facult\'e des Sciences, D\'epartement de Math\'ematiques, Laboratoire AGTS LR11ES53, BP 802, 3038 Sfax, Tunisie.}
\email{mabrouk.benammar@gmail.com}

\author[Mtawaa]{Wafa Mtawaa}
\address{Department of Mathematics, Faculty of Sciences of Tunis, University of Tunis El Manar, LR Analyse Non-Lin\'eaire et G\'eom\'etrie LR21ES08, El Manar 2, 2092 Tunis, Tunisia.}
\email{mtawaa.wafa@yahoo.fr}


\begin{abstract}
We reprove the classification of linear and bilinear differential operators between spaces of weighted densities that are invariant under $\Vect$ and under its super analogue, the contact algebra $\K$. The results themselves are due to Grozman and to Leites, Kochetkov and Weintrob; what is new is the method. Invariance under the whole algebra is reduced to invariance under $\slt$, resp.\ $\osp$, together with one extra vector field. Both on the line and on $\mathbb R^{1|1}$, the classification then comes down to two families of two-term recurrences. On $\mathbb R^{1|1}$ the bound on the order comes from the splitting of $\K$-densities into $\Vect$-densities, and no computer calculation is needed.
\end{abstract}

\maketitle

\section{Introduction}

Let $\Fl_\lambda$ be the space of $\lambda$-densities $f\,dx^\lambda$ on $\R$, with $\Vect$ acting by the Lie derivative. We look for the differential operators between tensor products of such modules that commute with this action, and it turns out there are very few. In the linear case one gets, up to scalars, only the identity and the de Rham differential $d:\Fl_0\to\Fl_1$. In the bilinear case one gets the product, the Poisson bracket $\Fl_a\otimes\Fl_b\to\Fl_{a+b+1}$,
\[
\{u,v\}_{a,b}=a\,uv'-b\,u'v,
\]
its compositions with $d$, and one exceptional operator $\Fl_{-2/3}\otimes\Fl_{-2/3}\to\Fl_{5/3}$ of order three, found by Grozman~\cite{Gr,Gr22}.

Grozman announced the bilinear classification in 1980~\cite{Gr}; his proof, which works for tensor fields on manifolds of any dimension, was only published in 2022~\cite{Gr22}. The linear case is older~\cite{Ru,FF}. On $\mathbb R^{1|1}$ the algebra $\Vect$ is replaced by the contact superalgebra $\K$, and the $\K$-invariant binary operators on weighted densities were classified by Leites, Kochetkov and Weintrob~\cite{LKW}; their list is recalled by Ben Ammar, Ben Fraj and Omri~\cite[(3.1)]{BBO}. For non-resonant weights, $\lambda_1+\lambda_2\notin-\frac12\N$, Conley~\cite[Corollary~7.3]{Con} recovered this classification by means of the step algebra of $\osp$ and pseudodifferential operators. The linear $\K$-invariant operators are the identity and $\Db:\sFl_0\to\sFl_{1/2}$~\cite{Ru,Le}.

A natural way into the problem is through the projective subalgebra $\slt\subset\Vect$. Its invariant bilinear operators are the Gordan (Rankin--Cohen) transvectants~\cite{Ra,Co,OT}, so for generic weights one has to decide which of them stay invariant under all of $\Vect$. At resonant weights the space of $\slt$-invariants is larger. The same question appears in the relative cohomology of $\Vect$~\cite{FF,Fu,AB}. On $\mathbb R^{1|1}$ the pair $(\K,\osp)$ plays the role of $(\Vect,\slt)$, and the $\osp$-invariant bilinear operators are the supertransvectants~\cite{GO,BJ}. The odd and even brackets among them are known to be $\K$-invariant~\cite{GT,GLS}.

Invariant bilinear operators are also what one needs to decide whether an infinitesimal deformation of a module of differential operators can be integrated, and this is how they enter the cohomological study begun by Feigin and Fuchs~\cite{FF}. Bouarroudj~\cite{Bou} computed the cohomology of $\slt$ with coefficients in the bilinear differential operators on weighted densities. In the super setting, Gargoubi, Mellouli and Ovsienko~\cite{GMO} studied the $\osp$-module of linear differential operators on the supercircle, and Basdouri and Ben Ammar~\cite{BB} computed $H^1(\osp;\mathfrak D_{\lambda,\mu})$. Basdouri, Ben Ammar, Ben Fraj, Boujelbene and Kammoun~\cite{BBBBK} computed the cohomology of $\K$ with coefficients in linear differential operators and classified the $\osp$-trivial deformations of the modules of symbols; for this they needed the supertransvectants listed by Gieres and Theisen~\cite{GT}. The $\osp$-cohomology with bilinear coefficients, the analogue of~\cite{Bou}, was computed in~\cite{BJS}. Related results on $\mathbb R^{1|2}$ and for $\mathfrak{osp}(n|2)$ are in~\cite{BF,BFB,BM,BFJS}. More recently Bovdi and Leites~\cite{BL25,BL26} described the $\slt$-invariant, resp.\ $\osp$-invariant, bilinear operators on weighted densities in terms of singular vectors.

The present work is closely related to that of Ben Ammar, Ben Fraj and
Omri~\cite{BBO}, who classified the $\mathcal K(n)$-invariant binary
differential operators on $\mathbb R^{1|n}$ for $n\ge2$ and used this
classification to compute the first cohomology of $\mathcal K(n)$,
$n\ge3$, with coefficients in linear differential operators. Their
starting point is the list for $n=1$, which they quote from~\cite{LKW}
without proof, together with the splitting of $\mathcal K(n)$-densities
into $\mathcal K(n-1)$-densities~\cite[Proposition~2.1]{BBO}. We give
here a proof of this initial step.

For $T:\Fl_{\lambda_1}\otimes\Fl_{\lambda_2}\to\Fl_\mu$ put $k=\mu-\lambda_1-\lambda_2$.

\begin{theorem}[Grozman~\cite{Gr,Gr22}]\label{thmvect}
All operators considered are of finite order.
\begin{enumerate}[label=\rm(\alph*),leftmargin=2em]
\item Every $\Vect$-invariant linear differential operator $\Fl_\lambda\to\Fl_\mu$ is a scalar multiple of the identity ($\mu=\lambda$) or of $d:\Fl_0\to\Fl_1$.
\item Let $T:\Fl_{\lambda_1}\otimes\Fl_{\lambda_2}\to\Fl_\mu$ be a non-zero $\Vect$-invariant bilinear differential operator. Then $k\in\{0,1,2,3\}$ and:
\begin{itemize}[leftmargin=1.8em,label={}]
\item[(i)] $k=0$: $T$ is a multiple of the product $fg$, for all weights.
\item[(ii)] $k=1$: if $(\lambda_1,\lambda_2)\ne(0,0)$, $T$ is a multiple of $\{f,g\}_{\lambda_1,\lambda_2}$; if $(\lambda_1,\lambda_2)=(0,0)$ the invariants form a plane spanned by $fg'$ and $f'g$.
\item[(iii)] $k=2$: a non-zero invariant exists iff $\lambda_1\lambda_2(\lambda_1+\lambda_2+1)=0$, and it is, up to a scalar,
\[
\{f',g\}_{1,\lambda_2}\ (\lambda_1=0),\qquad
\{f,g'\}_{\lambda_1,1}\ (\lambda_2=0),\qquad
d\{f,g\}_{\lambda_1,\lambda_2}\ (\lambda_1+\lambda_2=-1).
\]
\item[(iv)] $k=3$: a non-zero invariant exists iff
\[(\lambda_1,\lambda_2)\in\{(0,0),(-2,0),(0,-2),(-\tfrac23,-\tfrac23)\};\]
the operators are respectively
\[
\{f',g'\}_{1,1},\quad d\{f,g'\}_{-2,1},\quad d\{f',g\}_{1,-2},\quad 2(fg'''-f'''g)+3(f'g''-f''g').
\]
The last one is Grozman's operator.
\end{itemize}
Apart from $k=1$, $\lambda=(0,0)$, the space of invariants is one-dimensional.
\end{enumerate}
\end{theorem}

On $\mathbb R^{1|1}$, let $\sFl_\lambda$ be the space of $\lambda$-densities (Section~\ref{secprelim}) and $\Db=\partial_\theta-\theta\partial_x$. The odd and even brackets $J_1,J_2$ of Section~\ref{secosp} are $\K$-invariant operators $\sFl_{\lambda_1}\otimes\sFl_{\lambda_2}\to\sFl_{\lambda_1+\lambda_2+\frac12}$ and $\to\sFl_{\lambda_1+\lambda_2+1}$ respectively. For a bilinear operator $\sFl_{\lambda_1}\otimes\sFl_{\lambda_2}\to\sFl_\mu$ put $N=2(\mu-\lambda_1-\lambda_2)$.

\begin{theorem}[Leites--Kochetkov--Weintrob~\cite{LKW} for (b)]\label{thmsuper}
All operators considered are of finite order.
\begin{enumerate}[label=\rm(\alph*),leftmargin=2em]
\item Every $\K$-invariant linear differential operator $\sFl_\lambda\to\sFl_\mu$ is a scalar multiple of the identity or of $\Db:\sFl_0\to\sFl_{1/2}$.
\item Let $T:\sFl_{\lambda_1}\otimes\sFl_{\lambda_2}\to\sFl_\mu$ be a non-zero $\K$-invariant bilinear operator, $u,v$ homogeneous (the operator $\Db$ acting on the second factor carries the Koszul sign $(-1)^{|u|}$).
\begin{itemize}[leftmargin=1.8em,label={}]
\item[(i)] $N=0,1,2$: $T$ is a multiple of the product ($N=0$, all weights), of $J_1$ ($N=1$, $(\lambda_1,\lambda_2)\ne(0,0)$), of $J_2$ ($N=2$, all weights). For $N=1$ and $\lambda=(0,0)$, where $J_1\equiv0$, the invariants form a plane spanned by $\Db u\cdot v$ and $(-1)^{|u|}u\,\Db v$.
\item[(ii)] $N=3$: a non-zero invariant exists iff $\lambda_1\lambda_2(\lambda_1+\lambda_2+1)=0$, and it is, up to a scalar,
\[
J_2(\Db u,v)\ (\lambda_1=0),\qquad (-1)^{|u|}J_2(u,\Db v)\ (\lambda_2=0),\qquad \Db J_2(u,v)\ (\lambda_1+\lambda_2=-1);
\]
when several conditions hold, the corresponding operators are proportional.
\item[(iii)] $N=4$: a non-zero invariant exists iff $(\lambda_1,\lambda_2)\in\{(0,0),(-\frac32,0),(0,-\frac32)\}$, and it is respectively
\[
(-1)^{|u|}J_2(\Db u,\Db v),\qquad (-1)^{|u|}\Db J_2(u,\Db v),\qquad \Db J_2(\Db u,v).
\]
\item[(iv)] $N\ge5$: no non-zero invariant exists.
\end{itemize}
Every invariant is a composition of the product, $\Db$, $J_1$ and $J_2$, and the space of invariants is one-dimensional except for $N=1$, $\lambda=(0,0)$.
\end{enumerate}
\end{theorem}

Note that Grozman's exceptional operator has no counterpart on $\mathbb R^{1|1}$.

None of the classification statements above is new. Theorem~\ref{thmvect} is Grozman's, and Theorem~\ref{thmsuper}(b) is the result of~\cite{LKW}; our list agrees, up to normalisation, with the one recalled in~\cite[(3.1)]{BBO}. What we offer is a uniform proof of both along the same lines, valid for all weights, including the resonant ones.

The main point is that invariance under the whole algebra follows from invariance under the projective subalgebra and under one more vector field (Lemma~\ref{gen}). On the line, the $\slt$-invariants form the kernel of an explicit map $F$~\cite{AB}. We show that $X_{x^3}$ acts on this kernel through a second map $G$, so that the $\Vect$-invariants are exactly $\ker F\cap\ker G$ (Proposition~\ref{propFG}); the classification then comes down, for all weights, to two families of two-term recurrences. On $\mathbb R^{1|1}$ we start from the $\osp$-invariants of~\cite{BJ}, and the field $X_{x^2\theta}$ yields a second family of two-term recurrences (Lemma~\ref{lemG}), the analogue of $G$. The bound $N\le8$ on the order follows at once from Theorem~\ref{thmvect} and the decomposition $\sFl_\lambda\simeq\Fl_\lambda\oplus\Pi\Fl_{\lambda+1/2}$ (Proposition~\ref{boundN}).

From~\cite{AB} and~\cite{BJ} we only use the descriptions of the $\slt$- and $\osp$-invariants. Everything else is proved here: formula~\eqref{action} for an arbitrary vector field, the map $G$ and Proposition~\ref{propFG}, the generation lemma, the $\K$-invariance of $J_1,J_2$ (known from~\cite{GT,GLS}), the linear case (classical, cf.~\cite{Ru}), the bound $N\le8$ and Lemma~\ref{lemG}. All proofs are done by hand.

Section~\ref{secprelim} fixes the notation and proves the generation lemma. Section~\ref{secline} deals with the line and proves Theorem~\ref{thmvect}. Section~\ref{secK} deals with $\mathbb R^{1|1}$ and proves Theorem~\ref{thmsuper}.

\section{Preliminaries}\label{secprelim}

\subsection{Densities and operators on the line}
The space $\Fl_\lambda=\{f\,dx^\lambda: f\in C^\infty(\R)\}$ is a $\Vect$-module under
\[
L^\lambda_{X_h}(f\,dx^\lambda)=(hf'+\lambda h'f)\,dx^\lambda .
\]
Let $\mathcal D_{\lambda,\mu}$ be the space of multilinear differential operators $\Fl_{\lambda_1}\otimes\cdots\otimes\Fl_{\lambda_n}\to\Fl_\mu$ of \emph{finite order}, $\mathcal A=\sum_{|\alpha|\le m}a_\alpha(x)\prod_if_i^{(\alpha_i)}\,dx^\mu$. Finite order is assumed from the outset: Peetre's theorem~\cite{Pe1,Pe2} gives only locally finite order, so a uniform bound is an additional hypothesis. For invariant operators this is harmless, since invariance under $X_1=\partial_x$ forces constant coefficients (formula~\eqref{action} with $h=1$), so a bound on one interval is a bound on $\R$; the same holds on $\mathbb R^{1|1}$. The space $\mathcal D_{\lambda,\mu}$ is a $\Vect$-module via
\[
X_h\cdot\mathcal A=L^\mu_{X_h}\circ\mathcal A-\mathcal A\circ L^\lambda_{X_h},
\]
$L^\lambda_{X_h}$ acting on tensor products by the Leibniz rule; $\slt=\mathrm{Span}(X_1,X_x,X_{x^2})$. We write $\Delta^\alpha(f_1\otimes\cdots\otimes f_n)=\frac1{\alpha!}\prod_if_i^{(\alpha_i)}$, $t_i=-2\lambda_i$, $k=\mu-\sum_i\lambda_i$, and $K_k=\mathrm{Span}\{\Delta^\alpha:|\alpha|=k\}$.

\subsection{Contact vector fields on \texorpdfstring{$\mathbb R^{1|1}$}{R(1|1)}}\label{secsuperprelim}
Functions on $\mathbb R^{1|1}$ are $F=f_0(x)+f_1(x)\theta$. Put $D=\partial_\theta+\theta\partial_x$, $\Db=\partial_\theta-\theta\partial_x$, so $D^2=\partial_x$. The contact bracket and contact fields are
\begin{equation}\label{e21}
\{F,G\}=FG'-F'G+\tfrac12D(F)\Db(G),\qquad X_F=F\partial_x+\tfrac12D(F)\Db,\qquad [X_F,X_G]=X_{\{F,G\}},
\end{equation}
and they span $\K$. The subalgebra $\osp$ is spanned by $X_1,X_x,X_{x^2},X_\theta,X_{x\theta}$. For $\sigma=dx+\theta d\theta$, the space $\sFl_\lambda=\{G\sigma^\lambda\}$ is a $\K$-module under $L^\lambda_{X_F}(G\sigma^\lambda)=(X_F(G)+\lambda F'G)\sigma^\lambda$. Restricted to $\Vect$ via $f\mapsto f\partial_x+\frac12f'\theta\partial_\theta$ it splits as $\sFl_\lambda\simeq\Fl_\lambda\oplus\Pi(\Fl_{\lambda+1/2})$. The space $\mathfrak D_{\lambda,\mu}$ of finite-order multidifferential operators carries the action
\[
L_{X_F}\mathcal A=L^\mu_{X_F}\circ\mathcal A-(-1)^{|F||\mathcal A|}\mathcal A\circ L^\lambda_{X_F},
\]
with the Koszul sign rule throughout. The order of $\sum a_\alpha D^\alpha$ is $\max|\alpha|$ (each $D$ counting for one).

\subsection{One extra generator suffices}
\begin{lemma}\label{gen}
\begin{enumerate}[label=\rm(\alph*),leftmargin=2em]
\item $\slt$ and $X_{x^3}$ generate all polynomial vector fields. Hence $\mathcal A\in\mathcal D_{\lambda,\mu}$ is $\Vect$-invariant iff it is invariant under $\slt$ and $X_{x^3}$.
\item $\osp$ together with $X_{x^3}$ (or with $X_{x^2\theta}$) generates all $X_{x^k},X_{x^k\theta}$. Hence $\mathcal A\in\mathfrak D_{\lambda,\mu}$ is $\K$-invariant iff it is invariant under $\osp$ and $X_{x^3}$ (equivalently $\osp$ and $X_{x^2\theta}$).
\end{enumerate}
\end{lemma}

\begin{proof}
(a) Since $[X_{x^2},X_{x^m}]=(m-2)X_{x^{m+1}}$ for $m\ge3$, induction from $X_{x^3}$ gives every $X_{x^m}$. If $\mathcal A$ has order $\le m$, the value $(X_h\cdot\mathcal A)(f)(x_0)$ is linear in, and depends only on, the $(m+1)$-jet of $h$ at $x_0$ (Leibniz' rule). Replacing $h$ by its Taylor polynomial of degree $m+1$ does not change it, and for polynomial fields it vanishes.

(b) From~\eqref{e21} one gets $\{x^a,x^b\}=(b-a)x^{a+b-1}$, $\{x^a,x^b\theta\}=(b-\frac a2)x^{a+b-1}\theta$, $\{x^a\theta,x^b\theta\}=\frac12x^{a+b}$. Even fields are handled as in (a); odd ones follow from $[X_{x^{c+1}},X_\theta]=-\frac{c+1}2X_{x^c\theta}$; and $[X_{x\theta},X_{x^2\theta}]=\frac12X_{x^3}$ recovers $X_{x^3}$ from $X_{x^2\theta}$. For the invariance statement, a term of $(L_{X_F}\mathcal A)(G_1,\dots)$ involves at most $m+2$ derivatives of $F$, so the value depends only on the $(m+2)$-jets of $f_0,f_1$, and one concludes as in (a).
\end{proof}

\section{Classification on the line}\label{secline}

\subsection{Reduction to two linear maps}\label{secred}
For $h,a\in C^\infty(\R)$ and $\alpha\in\N^n$,
\begin{equation}\label{action}
X_h\cdot(a\,\Delta^\alpha)=h\,a'\,\Delta^\alpha+(k-|\alpha|)\,a\,h'\,\Delta^\alpha-a\sum_{i=1}^n\sum_{j=1}^{\alpha_i}\frac{h^{(j+1)}}{(j+1)!}\Big(\alpha_i-j-\tfrac{(j+1)t_i}{2}\Big)\Delta^{\alpha-j\eb_i}.
\end{equation}
Indeed, it suffices to take $a=1$. Then $L^\mu_{X_h}(\Delta^\alpha f)=h\sum_i(\alpha_i+1)\Delta^{\alpha+\eb_i}f+\mu h'\Delta^\alpha f$, while Leibniz' rule gives
\[
\tfrac1{p!}(hf')^{(p)}=\sum_{j=0}^p\tfrac{h^{(j)}}{j!}(p-j+1)\tfrac{f^{(p-j+1)}}{(p-j+1)!},\qquad
\tfrac1{p!}(h'f)^{(p)}=\sum_{j=0}^p(j+1)\tfrac{h^{(j+1)}}{(j+1)!}\tfrac{f^{(p-j)}}{(p-j)!}.
\]
The $j=0$ terms of the first sum cancel $h\sum_i(\alpha_i+1)\Delta^{\alpha+\eb_i}$; collecting the rest, the coefficient of $\Delta^{\alpha-j\eb_i}$ ($j\ge1$) is $-\frac{h^{(j+1)}}{(j+1)!}[(\alpha_i-j)+(j+1)\lambda_i]$ and that of $\Delta^\alpha$ is $h'(k-|\alpha|)$.

\begin{proposition}\label{propFG}
Let $\mathcal A\in\mathcal D_{\lambda,\mu}$ be $\slt$-invariant. Then $\mathcal A=\sum_{|\alpha|=k}A_\alpha\Delta^\alpha\in K_k$ has constant coefficients and
\[
X_{x^2}\cdot\mathcal A=F(\mathcal A),\qquad X_{x^3}\cdot\mathcal A=3x\,F(\mathcal A)-G(\mathcal A),
\]
where $F:K_k\to K_{k-1}$ and $G:K_k\to K_{k-2}$ are
\[
F(\Delta^\alpha)=\sum_{i:\alpha_i\ge1}(t_i+1-\alpha_i)\Delta^{\alpha-\eb_i},\qquad
G(\Delta^\alpha)=\sum_{i:\alpha_i\ge2}\Big(\alpha_i-2-\tfrac32t_i\Big)\Delta^{\alpha-2\eb_i}.
\]
Consequently $\mathcal A$ is $\slt$-invariant iff $\mathcal A\in\ker F$ (with $K_k=0$ if $k\notin\N$), and $\Vect$-invariant iff $\mathcal A\in\ker F\cap\ker G$.
\end{proposition}

\begin{proof}
Take $h=1$ in~\eqref{action}: the coefficients are constant. Take $h=x$: $a_\alpha=0$ unless $|\alpha|=k$, and then the $h'$-terms drop out. Taking $h=x^2$ ($h''/2=1$) gives $F$; taking $h=x^3$ ($h''/2=3x$, $h'''/6=1$, $h^{(4)}=0$) gives $3xF-G$. The last claim follows from Lemma~\ref{gen}(a).
\end{proof}

For $h\in\slt$, \eqref{action} recovers the formula of~\cite{AB}; its extension to arbitrary $h$, the map $G$ and Proposition~\ref{propFG} are new. In short, a $\Vect$-invariant operator is a constant-coefficient operator of order $k$ subject to the two linear conditions $F=0$ and $G=0$.

\subsection{The linear case}\label{seclin}
Here $K_k=\R\Delta^{(k)}$, $F(\Delta^{(k)})=(t+1-k)\Delta^{(k-1)}$ and $G(\Delta^{(k)})=(k-2-\frac32t)\Delta^{(k-2)}$. For $k=0$, $\ker F=K_0$ gives the identity. For $k\ge1$, $\ker F\ne0$ iff $t=k-1$, that is $\lambda=\frac{1-k}2$, giving the Bol operator $\partial^k$. Since $G=0$ for $k\le1$, the identity and $d$ ($\lambda=0$) are $\Vect$-invariant. For $k\ge2$ and $t=k-1$,
\[
G(\Delta^{(k)})=-\tfrac{k+1}2\,\Delta^{(k-2)}\ne0,
\]
so the Bol operators of order $\ge2$ are $\slt$-invariant but not $\Vect$-invariant. This proves Theorem~\ref{thmvect}(a). \qed

\subsection{The bilinear case: setting and existence}\label{secbil}
Let $n=2$ and $\mathcal A=\sum_{a=0}^kA_a\Delta^{(a,k-a)}$. By Proposition~\ref{propFG}, $\mathcal A$ is $\Vect$-invariant iff
\begin{align}
c_bA_{b+1}+d_bA_b&=0,\quad c_b=b-t_1,\ d_b=k-1-b-t_2,\quad 0\le b\le k-1,\tag{$F_b$}\\
g_bA_{b+2}+h_bA_b&=0,\quad g_b=b-\tfrac32t_1,\ h_b=k-2-b-\tfrac32t_2,\quad 0\le b\le k-2.\tag{$G_b$}
\end{align}
Exchanging $f$ and $g$ acts by $A_a\mapsto A_{k-a}$, $(t_1,t_2)\mapsto(t_2,t_1)$, and swaps $(F_b)\leftrightarrow(F_{k-1-b})$, $(G_b)\leftrightarrow(G_{k-2-b})$.

\emph{Low orders and existence.} For $k=0$, $F=G=0$ and we get the product. For $k=1$, $G=0$ and $\ker F$ is given by $t_1A_1+t_2A_0=0$, i.e.\ $\{f,g\}_{\lambda_1,\lambda_2}$, and the whole of $K_1$ when $t_1=t_2=0$. For $k=2,3$ the operators listed in Theorem~\ref{thmvect}(b), apart from Grozman's, are compositions of the product, $d$ and the bracket, hence $\Vect$-invariant by (a) and the case $k=1$; they are non-zero, e.g.\ $\{f',g\}_{1,\lambda_2}=f'g'-\lambda_2f''g$, $d\{f,g\}=\lambda_1fg''+(\lambda_1-\lambda_2)f'g'-\lambda_2f''g$ for $\lambda_1+\lambda_2=-1$, $\{f',g'\}_{1,1}=f'g''-f''g'$. For Grozman's operator at $t=(\frac43,\frac43)$ the coordinates are $A=6(2,1,-1,-2)$, and one checks directly $(F_b)$: $-\frac43\cdot1+\frac23\cdot2=0$, $-\frac13(-1)-\frac13\cdot1=0$, $\frac23(-2)-\frac43(-1)=0$, and $(G_b)$: $-2(-1)-1\cdot2=0$, $-1(-2)-2\cdot1=0$.

It remains to show there are no other invariants. We split according to whether $t_1\in\{0,\dots,k-1\}$.

\subsection{Non-existence I: \texorpdfstring{$t_1\notin\{0,\dots,k-1\}$}{t1 outside {0,...,k-1}}}\label{secnonres}
Here no $c_b$ vanishes, so $(F_b)$ reads $A_{b+1}=r_bA_b$ with $r_b=-d_b/c_b$, and a non-zero solution has $A_0\ne0$. Then $(G_b)$ becomes $A_b P_b/(c_bc_{b+1})=0$ with $P_b=g_bd_bd_{b+1}+h_bc_bc_{b+1}$, so $P_b=0$ whenever $A_b\ne0$. We have $A_0\ne0$; $A_1\ne0$ iff $t_2\ne k-1$; $A_2\ne0$ iff $t_2\notin\{k-1,k-2\}$. Expanding, the cubic terms cancel and $P_b=p_2b^2+p_1b+p_0$ with
\[
p_2=\tfrac12(t_1+t_2-2k),\qquad p_1=\tfrac12\big(2k^2+2kt_1-4kt_2-4k-2t_1^2+t_1+2t_2^2+3t_2\big),
\]
and $p_0=-\frac12t_1(3k^2-2kt_1-6kt_2-7k+3t_1t_2+4t_1+3t_2^2+6t_2+2)$.

\begin{proposition}\label{nonres}
Let $k\ge2$ and $t_1\notin\{0,\dots,k-1\}$.
\begin{enumerate}[label=\rm(\roman*),leftmargin=2em]
\item If $k=2$, a non-zero solution exists iff $t_2(2-t_1-t_2)=0$.
\item If $k=3$, iff $(t_1,t_2)\in\{(4,0),(\frac43,\frac43)\}$.
\item If $k\ge4$, there is none.
\end{enumerate}
\end{proposition}

\begin{proof}
(i) Only $(G_0)$ matters: $P_0=-\frac32t_1t_2(t_1+t_2-2)=0$ and $t_1\ne0$.

(ii) If $t_2=2$ then $A_1=A_2=A_3=0$ and $(G_0)$ gives $-2A_0=0$, impossible. Otherwise $P_0=P_1=0$ with
\[
P_0=-\tfrac12t_1(3t_1t_2-2t_1+3t_2^2-12t_2+8),\quad P_1=-\tfrac12t_2(3t_1^2+3t_1t_2-12t_1-2t_2+8).
\]
Their common zeros are $(0,0),(0,4),(1,1),(\frac43,\frac43),(4,0)$; those with $t_1\notin\{0,1,2\}$ are $(\frac43,\frac43)$ and $(4,0)$, and for these $(G_0),(G_1)$ hold.

(iii) If $t_2=k-1$ then $A_1=\dots=A_k=0$ and $(G_0)$ gives $-\frac{k+1}2A_0=0$; if $t_2=k-2$, then $A_2=\dots=A_k=0$ and $(G_0)$ gives $-\frac{k-2}2A_0=0$; both contradict $A_0\ne0$. Otherwise $A_0,A_1,A_2\ne0$ and $0,1,2\le k-2$, so $P_0=P_1=P_2=0$, whence $p_2=p_1=p_0=0$. Now $p_2=0$ gives $t_2=2k-t_1$, so $p_1=(k+1)(k-t_1)$, hence $t_1=t_2=k$, where $p_0=-\frac12k(k+1)(k+2)\ne0$, a contradiction.
\end{proof}
By symmetry the same holds when $t_2\notin\{0,\dots,k-1\}$.

\subsection{Non-existence II: \texorpdfstring{$t_1,t_2\in\{0,\dots,k-1\}$}{t1, t2 in {0,...,k-1}}}\label{secres}
Put $s=t_1$, $u=k-1-t_2$, so $c_s=d_u=0$. Solving $(F_b)$ gives three situations: (I) $s<u$: one block $[s+1,u]$ of non-zero coefficients; (II) $s>u$: two blocks $[0,u]$ and $[s+1,k]$; (III) $s=u$, i.e.\ $t_1+t_2=k-1$: $A=(\alpha,\dots,\alpha,\beta,\dots,\beta)$ with $s+1$ entries $\alpha$ and $k-s$ entries $\beta$.

\begin{proposition}\label{res}
Let $t_1,t_2\in\{0,\dots,k-1\}$, $k\ge2$. Then $(F_b),(G_b)$ have a non-zero solution iff $k=2$ (all four pairs in $\{0,1\}^2$) or $k=3$ and $(t_1,t_2)=(0,0)$.
\end{proposition}

\begin{proof}
\emph{Case (I).} If $s\ge1$, then $(G_{s-1})$ reads $g_{s-1}A_{s+1}=0$ with $g_{s-1}=-\frac{s+2}2\ne0$, so the block vanishes. If $s=0$ and $t_2\ge1$, then $(G_u)$ gives $h_uA_u=-\frac{t_2+2}2A_u=0$ and the block vanishes. There remains $t_1=t_2=0$, block $[1,k-1]$ with $\rho_b=-\frac{k-1-b}b$, and for $1\le b\le k-3$, $(G_b)$ becomes $\frac{k(k-2-b)}{b+1}A_b=0$: the block vanishes for $k\ge4$, while $k=3$ gives $f'g''-f''g'$ and $k=2$ gives $f'g'$.

\emph{Case (II).} Here $t_2\ge1$, so $u\le k-2$. If $s\ge u+2$, $(G_u)$ gives $-\frac{t_2+2}2A_u=0$, killing $[0,u]$; by symmetry $[s+1,k]$ vanishes too. If $s=u+1$ and $u\ge1$, $(G_{u-1})$ gives $A_{u-1}=0$, hence the first block vanishes, and $(G_u)$ gives $-\frac{u+3}2A_{u+2}=0$, killing the second. If $s=u+1$, $u=0$ and $k\ge3$, then $(G_1)$ gives $A_3=0$, hence the second block vanishes, and $(G_0)$ gives $-\frac{k+1}2A_0=0$. For $k=2$, $t=(1,1)$, only $(G_0)$ remains and gives $A=(1,0,-1)$, i.e.\ $\frac12(fg''-f''g)=-d\{f,g\}_{-1/2,-1/2}$.

\emph{Case (III).} Here $(G_b)$ reads $(2b-3s)A_{b+2}-(k+1+2b-3s)A_b=0$. For $b+2\le s$ it gives $(k+1)\alpha=0$, for $s+1\le b\le k-2$ it gives $(k+1)\beta=0$, and the mixed equations are $(s+2)\beta+(k-1-s)\alpha=0$ ($b=s-1$) and $s\beta+(k+1-s)\alpha=0$ ($b=s$). For $k\ge4$: if $s\ge2$ then $\alpha=0$, if $s\le k-3$ then $\beta=0$, and the mixed equations conclude in the remaining cases ($s\in\{0,1\}$ or $s\in\{k-2,k-1\}$); so there is no solution. For $k=3$, direct inspection of the equations for $s=0,1,2$ gives none. For $k=2$, $s=0,1$ leave exactly $\{f',g\}_{1,-1/2}$ and $\{f,g'\}_{-1/2,1}$.
\end{proof}

 Propositions~\ref{nonres} and~\ref{res} and the symmetry cover all pairs. For $k=2$ the union is $t_1t_2(2-t_1-t_2)=0$, i.e.\ $\lambda_1\lambda_2(\lambda_1+\lambda_2+1)=0$; for $k=3$ it is $\{(4,0),(\frac43,\frac43),(0,4),(0,0)\}$, i.e.\ $\lambda\in\{(-2,0),(-\frac23,-\frac23),(0,-2),(0,0)\}$; for $k\ge4$ it is empty. The solution space is a line in all listed cases except $k=1$, $\lambda=(0,0)$. This proves Theorem~\ref{thmvect}(b). \qed

\medskip\noindent\emph{Independent check.} As a consistency check (not used in the proof), we computed $\dim(\ker F\cap\ker G)$ by exact rational linear algebra at $28\,202$ points $(k,t_1,t_2)$ with $0\le k\le7$, including all resonant pairs; the results agree with Theorem~\ref{thmvect}(b).
\section{Classification on \texorpdfstring{$\mathbb R^{1|1}$}{R(1|1)}}\label{secK}

\subsection{The \texorpdfstring{$\osp$}{osp(1|2)}-invariant operators}\label{secosp}
We recall the description from~\cite{BJ}. Put $\kappa(k,\lambda)=\lambda+\frac{k-1}4$ for $k$ odd, $\kappa(k,\lambda)=-\frac k4$ for $k$ even, $\varepsilon_i(\alpha)=(-1)^{\alpha_1+\cdots+\alpha_{i-1}}$, and
\[
\omega^\alpha=D^\alpha-2\!\!\sum_{i:\alpha_i\ \mathrm{odd}}\!\!\varepsilon_i(\alpha)\,\theta D^{\alpha+\eb_i}.
\]

\begin{proposition}[\cite{BJ}, Cor.~4.6 and Thm.~5.2]\label{ospinv}
An operator $\psi\in\mathfrak D_{\lambda,\mu}$ is $\osp$-invariant iff $N=2(\mu-\sum\lambda_i)\in\N$ and $\psi=\sum_{|\alpha|=N}c_\alpha\omega^\alpha$ with
\begin{equation}\label{e49}
\sum_{j=1}^n\varepsilon_j(\beta)\,\kappa(\beta_j+1,\lambda_j)\,c_{\beta+\eb_j}=0\qquad\text{for all }|\beta|=N-1 .
\end{equation}
Such an operator has parity $N\bmod2$. For $n\ge2$ the solution space has dimension $\binom{N+n-2}{n-2}+\Delta_N$, where $\Delta_N=0$ unless $\lambda_i=-\nu_i/2$ with $\nu_i\in\N$ for all $i$ and $\max(\nu_1+\cdots+\nu_n,2\nu_1,\dots,2\nu_n)+1\le N\le2(\nu_1+\cdots+\nu_n)+1$.
\end{proposition}

For $n=1$, \eqref{e49} reads $\kappa(N,\lambda)c_N=0$, so the invariants are the identity and, for $N=2\nu+1$ and $\lambda=-\nu/2$, the operator $\omega^{2\nu+1}$. For $n=2$, with $c_k=c_{(k,N-k)}$,
\begin{equation}\label{e49b}
\kappa(k+1,\lambda_1)\,c_{k+1}+(-1)^k\kappa(N-k,\lambda_2)\,c_k=0,\qquad 0\le k\le N-1 ,
\end{equation}
For homogeneous $F,G$ one finds $\omega^{(1,0)}=\Db F\cdot G$, $\omega^{(0,1)}=(-1)^{|F|}F\Db G$, $\omega^{(2,0)}=F'G$, $\omega^{(0,2)}=FG'$, $\omega^{(1,1)}=(-1)^{|F|}\Db F\Db G$, so that
\begin{align}
J_1(F,G)&=\lambda_2\,\Db F\cdot G-(-1)^{|F|}\lambda_1\,F\,\Db G,\\
J_2(F,G)&=2\lambda_2\,F'G-2\lambda_1\,FG'-(-1)^{|F|}\,\Db F\,\Db G.
\end{align}
These are the classical odd and even brackets~\cite{GT,GLS}. Their $\K$-invariance, for all weights, is a consequence of the following lemma.

\begin{lemma}\label{lemlow}
Every $\osp$-invariant operator with $N\le2$ is $\K$-invariant.
\end{lemma}

\begin{proof}
Let $\psi$ be such an operator and $\mathcal A=L_{X_{x^2\theta}}\psi$. By Lemma~\ref{gen}(b) it suffices to show that $\mathcal A=0$. By~\eqref{e21},
\[
[X_1,X_{x^2\theta}]=2X_{x\theta},\qquad[X_\theta,X_{x^2\theta}]=\tfrac12X_{x^2},\qquad[X_x,X_{x^2\theta}]=\tfrac32X_{x^2\theta}.
\]
Since $\psi$ is $\osp$-invariant, it follows that $X_1\cdot\mathcal A=0$, $X_\theta\cdot\mathcal A=0$ and $X_x\cdot\mathcal A=\frac32\mathcal A$. Hence $\mathcal A$ has constant coefficients,
\[
\mathcal A=\sum_\alpha u_\alpha D^\alpha+\sum_\beta w_\beta\,\theta D^\beta .
\]
Now $X_x$ multiplies $D^\alpha$ by $\frac{N-|\alpha|}2$ and $\theta D^\beta$ by $\frac{N+1-|\beta|}2$. So $|\alpha|=N-3<0$ and $|\beta|=N-2$, whence $u=0$. Finally $X_\theta=\frac12D$, and the $\theta$-free part of $X_\theta\cdot\mathcal A$ is $\frac12\sum_\beta w_\beta D^\beta$. Therefore $w=0$.
\end{proof}

\subsection{The linear case}
Let $\psi$ be $\K$-invariant on $\sFl_\lambda$. By the above, either $\psi=\mathrm{id}$, or $N=2\nu+1$, $\lambda=-\nu/2$, $\psi=\omega^{2\nu+1}=D^{2\nu+1}-2\theta D^{2\nu+2}$. For $\nu=0$, $\omega^1=\Db$, and $[X_F,\Db]=-\frac12F'\Db$ (a direct computation, or Lemma~\ref{lemlow}) shows that $\Db:\sFl_0\to\sFl_{1/2}$ is $\K$-invariant.

For $\nu\ge1$ we show that $\psi$ is not $X_{x^2\theta}$-invariant. Put $T=L^\lambda_{X_{x^2\theta}}$; then $T(x^m)=(\frac m2+2\lambda)\theta x^{m+1}$, so $T(x^{\nu-1})=-\frac{\nu+1}2\theta x^\nu$. Since $\psi(x^{\nu-1})=0$ and $\psi(\theta x^\nu)=\nu!$, and both $\psi$ and $X_{x^2\theta}$ are odd,
\[
(L_{X_{x^2\theta}}\psi)(x^{\nu-1})=\psi\big(T(x^{\nu-1})\big)=-\tfrac{\nu+1}2\,\nu!\ne0.
\]
This proves Theorem~\ref{thmsuper}(a). \qed

\subsection{The bilinear case}\label{seckbil}
\begin{proposition}\label{boundN}
A non-zero $\K$-invariant bilinear operator satisfies $N\le8$.
\end{proposition}

\begin{proof}
Via $\Vect\subset\K$ and $\sFl_\lambda\simeq\Fl_\lambda\oplus\Pi\Fl_{\lambda+1/2}$, a $\K$-invariant operator is a sum of $\Vect$-invariant components $\Fl_{\lambda_1+\varepsilon_1/2}\otimes\Fl_{\lambda_2+\varepsilon_2/2}\to\Fl_{\mu+\varepsilon/2}$, one of which is non-zero, of order $k'$ with $N=2k'+m$, $m=\varepsilon_1+\varepsilon_2-\varepsilon\in\{-1,0,1,2\}$. By Theorem~\ref{thmvect}(b), $k'\le3$, so $N\le8$.
\end{proof}

For $N\le2$, the system~\eqref{e49b} has a one-dimensional solution space, except for $N=1$, $\lambda=(0,0)$, where it is two-dimensional. By Lemma~\ref{lemlow} all these solutions are $\K$-invariant, which gives Theorem~\ref{thmsuper}(b)(i). For $N=3,4$ the operators of Theorem~\ref{thmsuper}(b) are compositions of $\Db$ and $J_2$, hence $\K$-invariant, the Koszul sign accounting for the passage of $\Db$ through the first factor. They are non-zero: for $N=3$ they take a non-zero value on $(\theta,x)$ (first two families: $\mp1$) or $(\theta,\theta x)$ (third: $-\theta$), and for $N=4$ a non-zero constant value on $(\theta,\theta x)$, whatever the free weight. At $\lambda=(0,0)$ and $N=3$ the operators are proportional: $J_2(\Db u,v)=-(-1)^{|u|}J_2(u,\Db v)$.

It remains to show that there are no other invariants for $3\le N\le8$.

\begin{lemma}\label{lemG}
Let $\psi=\sum_{a=0}^Nc_a\,\omega^{(a,N-a)}$ be $\K$-invariant, $N\ge3$. Put
\[
\tau(2j,\lambda)=\tfrac{j(j-1)}2,\qquad\tau(2j+1,\lambda)=\tfrac{j(j-1+4\lambda)}2 .
\]
Then, for all $p,q\ge0$ with $p+q=N-3$,
\begin{equation}\tag{$G'_p$}
(-1)^q\,\tau(p+3,\lambda_1)\,c_{p+3}+\tau(q+3,\lambda_2)\,c_p=0 .
\end{equation}
\end{lemma}

\begin{proof}
Put $e_{2j}=x^j$, $e_{2j+1}=\theta x^j$ and $n_a=D^ae_a$, a non-zero constant; $e_a$ has parity $a\bmod2$. Let $T_\lambda=L^\lambda_{X_{x^2\theta}}$. Since $T_\lambda(x^j)=(\frac j2+2\lambda)\theta x^{j+1}$ and $T_\lambda(\theta x^j)=\frac12x^{j+2}$, one gets
\[
T_\lambda e_p=\tau(p+3,\lambda)\,\frac{n_p}{n_{p+3}}\,e_{p+3}.
\]
Evaluate $(L_{X_{x^2\theta}}\psi)(e_p,e_q)$ at $x=0$, $\theta=0$. The term $T_\mu\psi(e_p,e_q)$ vanishes there. Moreover, for $a+b=N$, one has $\psi(e_a,e_b)(0)=(-1)^{ab}c_a\,n_an_b$. Hence
\begin{align*}
0&=\psi(T_{\lambda_1}e_p,e_q)(0)+(-1)^p\,\psi(e_p,T_{\lambda_2}e_q)(0)\\
&=(-1)^{pq}n_pn_q\big((-1)^q\tau(p+3,\lambda_1)c_{p+3}+\tau(q+3,\lambda_2)c_p\big).
\end{align*}
\end{proof}

\begin{proposition}\label{propK}
Let $3\le N\le8$. The system formed by~\eqref{e49b} and $(G'_p)$ has a non-zero solution iff either $N=3$ and $\lambda_1\lambda_2(\lambda_1+\lambda_2+1)=0$, or $N=4$ and $(\lambda_1,\lambda_2)\in\{(0,0),(-\frac32,0),(0,-\frac32)\}$. The solution space is then one-dimensional.
\end{proposition}

\begin{proof}
Write $x=\lambda_1$, $y=\lambda_2$. The system is invariant under the exchange of the two arguments.

\emph{$N=3$.} The equations are $c_2=c_1$ and
\[
(y+\tfrac12)c_0+xc_1=0,\qquad yc_1+(x+\tfrac12)c_3=0,\qquad yc_0+xc_3=0 .
\]
The determinant of the last three, in $(c_0,c_1,c_3)$, is $xy(x+y+1)$, and their rank is always at least $2$.

\emph{$N=4$.} The equations \eqref{e49b} read $c_0=xc_1$, $c_2=-(2y+1)c_1=(2x+1)c_3$, $c_4=-yc_3$, and $(G'_0),(G'_1)$ read $c_0=2xc_3$, $c_4=-2yc_1$. Hence
\[
x(c_1-2c_3)=0,\qquad y(c_3-2c_1)=0,\qquad(2x+1)c_3+(2y+1)c_1=0,
\]
and the solution is determined by $(c_1,c_3)$. If $x=y=0$, then $c_3=-c_1$. If $x=0\ne y$, then $c_3=2c_1$ and $(2y+3)c_1=0$, so $y=-\frac32$; similarly if $y=0\ne x$. If $xy\ne0$, then $c_1=2c_3$ and $c_3=2c_1$, so there is no solution.

\emph{$N=5$.} The equations \eqref{e49b} read $c_2=2c_1$, $c_4=\frac12c_3$ and
\[
(y+1)c_0+xc_1=0,\quad(x+\tfrac12)c_3+(2y+1)c_1=0,\quad(x+1)c_5+yc_4=0,
\]
while $(G'_0),(G'_1),(G'_2)$ read
\[
2xc_3+(4y+1)c_0=0,\qquad c_4=c_1,\qquad(4x+1)c_5+4yc_1=0 .
\]
Thus $c_3=2c_1$ and $(x+y+1)c_1=0$. If $c_1=0$, the remaining equations give $c_0=c_5=0$. If $c_1\ne0$, then $y=-1-x$, $x(c_1-c_0)=0$ and $4xc_1=(4x+3)c_0$. For $x\ne0$ this gives $c_0=c_1$ and then $c_1=0$. For $x=0$, $y=-1$, we get $c_5=c_1$ from $(x+1)c_5+yc_4=0$ and $c_5=4c_1$ from $(G'_2)$, a contradiction.

\emph{$N=6$.} The equations \eqref{e49b} read
\begin{gather*}
xc_1=\tfrac32c_0,\quad(x+\tfrac12)c_3=c_2,\quad(x+1)c_5=\tfrac12c_4,\\
c_2=-2(y+1)c_1,\quad c_4=-(y+\tfrac12)c_3,\quad\tfrac32c_6=-yc_5,
\end{gather*}
and $(G'_0),\dots,(G'_3)$ read
\[
3c_0=2xc_3,\quad c_4=-(4y+1)c_1,\quad c_2=(4x+1)c_5,\quad 3c_6=-2yc_3 .
\]
Hence $x(c_1-c_3)=0$, $y(c_5-c_3)=0$ and
\[
(4y+1)c_1=(y+\tfrac12)c_3,\quad(4x+1)c_5=(x+\tfrac12)c_3,\quad(x+\tfrac12)c_3=-2(y+1)c_1 .
\]
If $c_3=0$, all $c_a$ vanish. Take $c_3=1$. If $x\ne0$, then $c_1=1$, so $y=-\frac16$ and $x=-\frac{13}6$; then $c_5=1$ and the second relation gives $x=-\frac16$, a contradiction. By symmetry $x=y=0$, and then $c_1=\frac12$ and $c_1=-\frac14$, a contradiction.

\emph{$N=7$.} The equations \eqref{e49b} read $c_2=3c_1$, $c_4=c_3$, $c_6=\frac13c_5$ and
\begin{gather*}
(y+\tfrac32)c_0+xc_1=0,\qquad(x+\tfrac12)c_3+3(y+1)c_1=0,\\
(x+1)c_5+(y+\tfrac12)c_3=0,\qquad(x+\tfrac32)c_7+\tfrac13yc_5=0 .
\end{gather*}
Now $(G'_1)$ and $(G'_3)$ give $c_3=3c_1=c_5$. Putting $t=c_1$, the relation $(x+\tfrac12)c_3+3(y+1)c_1=0$ and $(G'_2)$ read
\[
3(x+y+\tfrac32)t=0,\qquad 3(4x+4y+2)t=0,
\]
so $t=0$. Then $(G'_0)$, $(G'_4)$ together with $(y+\tfrac32)c_0+xc_1=0$ and $(x+\tfrac32)c_7+\tfrac13yc_5=0$, give $c_0=c_7=0$.

\emph{$N=8$.} The equations \eqref{e49b} read
\begin{gather*}
xc_1=2c_0,\quad(x+\tfrac12)c_3=\tfrac32c_2,\quad(x+1)c_5=c_4,\quad(x+\tfrac32)c_7=\tfrac12c_6,\\
c_2=-(2y+3)c_1,\quad c_4=-(y+1)c_3,\quad\tfrac32c_6=-(y+\tfrac12)c_5,\quad 2c_8=-yc_7,
\end{gather*}
and $(G'_0),\dots,(G'_5)$ read
\begin{gather*}
6c_0=2xc_3,\quad c_4=-(6y+3)c_1,\quad 3c_2=(4x+1)c_5,\\
3c_6=-(4y+1)c_3,\quad c_4=(6x+3)c_7,\quad 6c_8=-2yc_5 .
\end{gather*}
It follows that $x(3c_1-2c_3)=0$, $y(2c_5-3c_7)=0$ and
\begin{align*}
&(6y+3)c_1=(y+1)c_3, && (6x+3)c_7=(x+1)c_5,\\
&(4y+1)c_3=(2y+1)c_5, && (4x+1)c_5=(2x+1)c_3,\\
&(y+1)c_3+(x+1)c_5=0, && (2x+1)c_3=-3(2y+3)c_1 .
\end{align*}
If $c_3=c_5=0$, all $c_a$ vanish. If $x=y=0$, then $c_3=-c_5$ and $c_3=c_5$. If $x=0\ne y$, then $c_5=c_3$ and $(y+2)c_3=0$; for $y=-2$ the relation $(4y+1)c_3=(2y+1)c_5$ gives $c_3=0$. The case $y=0\ne x$ is symmetric. If $xy\ne0$, then $c_1=\frac23c_3$, $c_7=\frac23c_5$, so $(3y+1)c_3=0=(3x+1)c_5$. If $c_3=0\ne c_5$, then $y=-\frac12$, $x=-1$ and $(3x+1)c_5\ne0$; hence $c_3\ne0$, and likewise $c_5\ne0$. Then $x=y=-\frac13$, and the last relation reads $\frac13c_3=-14c_3$, a contradiction.
\end{proof}

\emph{End of the proof of Theorem~\ref{thmsuper}(b).} A $\K$-invariant operator satisfies $N\le8$ (Proposition~\ref{boundN}), and its coefficients satisfy~\eqref{e49b} (Proposition~\ref{ospinv}) and $(G'_p)$ (Lemma~\ref{lemG}). Proposition~\ref{propK} and the operators constructed above give (ii)--(iv). \qed

\end{document}